\documentclass[11pt]{article}

\usepackage[a4paper,margin=1in]{geometry}
\usepackage{amsmath,amssymb,amsthm,mathtools}
\usepackage{microtype}
\usepackage{tikz}
\usepackage{caption}
\usepackage{subcaption}
\usepackage{cite}
\usepackage[hidelinks]{hyperref}
\hypersetup{
  pdftitle={Universality of Rational Exponents in Generalized Turan Problems},
  pdfauthor={Jinze Hu, Zhen Liu, Chuanshu Wu}
}

\newtheorem{theorem}{Theorem}[section]
\newtheorem{lemma}[theorem]{Lemma}
\newtheorem{proposition}[theorem]{Proposition}
\newtheorem{corollary}[theorem]{Corollary}
\newtheorem{question}[theorem]{Question}

\theoremstyle{remark}

\newcommand{\ex}{\operatorname{ex}}

\newcommand{\diam}{\operatorname{diam}}
\newcommand{\dist}{\operatorname{dist}}

\title{Universality of Rational Exponents in Generalized Tur\'an Problems}
\author{Jinze Hu\thanks{Email: \texttt{hujinze@fzu.edu.cn}}\qquad\quad Zhen Liu\thanks{Email: \texttt{1552580575@qq.com}}\qquad\quad Chuanshu Wu\thanks{Email: \texttt{cswu97@126.com}}\\[6pt]
{\normalsize Center for Discrete Mathematics, Fuzhou University,}\\
{\normalsize Fujian, 350003, China}}
\date{}

\begin{document}
\maketitle

\begin{abstract}
Let $\ex(n,H,F)$ denote the maximum number of copies of $H$ in an $n$-vertex $F$-free graph.
For any $d\times d$ matrix $(\alpha_{ij})$ of rational numbers in $[1,\infty)$, we construct graphs $H$ and $F$ on the same vertex set sharing a star with edges $e_1,\ldots,e_d$ such that
$\ex(n,H-e_i,F-e_j)=\Theta(n^{\alpha_{ij}})$ for all $i,j$.
The graphs $H-e_i$ and $F-e_j$ have diameters two and four, respectively, answering a question of Hou and Yang.
For each positive integer $d$, a single connected forbidden graph realizes all exponents $1+k/d$, $k=0,1,\ldots$, with connected counting graphs.

\end{abstract}

\section{Introduction}
Throughout this paper, all graphs are finite, simple, and undirected. For a graph $G$, let $V(G)$ and $E(G)$ denote its vertex and edge sets, respectively, and write $v(G)=|V(G)|$ and $e(G)=|E(G)|$. A graph $H$ is a \emph{subgraph} of $G$ if $V(H)\subseteq V(G)$ and $E(H)\subseteq E(G)$. A subgraph $H$ of $G$ is \emph{spanning} if $V(H)=V(G)$. A \emph{copy} of $H$ in $G$ is a subgraph of $G$ isomorphic to $H$, not necessarily induced. Let $N(H,G)$ denote the number of copies of $H$ in $G$. Let $\mathcal F$ be a finite family of graphs, each having at least one edge. A graph $G$ is \emph{$\mathcal F$-free} if it contains no member of $\mathcal F$ as a subgraph. The \emph{generalized Tur\'an number} $\ex(n,H,\mathcal F)$ is defined by
\[
\ex(n,H,\mathcal F)
:=\max\bigl\{N(H,G):v(G)=n
\text{ and }G\text{ is }\mathcal F\text{-free}\bigr\}.
\]
When $\mathcal F=\{F\}$, we write $\ex(n,H,F)$ instead of $\ex(n,H,\mathcal F)$. The systematic study of generalized Tur\'an numbers was initiated by Alon and Shikhelman~\cite{AlonShikhelman2016}; see the recent survey of Gerbner and Palmer~\cite{GerbnerPalmer2026} for further developments.

For a positive integer $t$, let $K_t$ denote the complete graph on $t$ vertices. Taking $H=K_2$ gives the classical Tur\'an numbers $\ex(n,\mathcal F):=\ex(n,K_2,\mathcal F)$ and $\ex(n,F):=\ex(n,K_2,F)$. Following the classical results of Mantel~\cite{Mantel1907} and Tur\'an~\cite{Turan1941}, the Erd\H{o}s--Stone--Simonovits theorem~\cite{ErdosStone1946,ErdosSimonovits1966} determines the asymptotic behaviour of $\ex(n,F)$ for every non-bipartite graph $F$. For bipartite graphs $F$, however, even the order of magnitude of $\ex(n,F)$ remains unknown in many cases, despite substantial progress since the classical results of K\H{o}v\'ari, S\'os and Tur\'an~\cite{KovariSosTuran1954} and Bondy and Simonovits~\cite{BondySimonovits1974}; see~\cite{AlonRonyaiSzabo1999,Bukh2015,Bukh2024,ConlonJanzerLee2021,FurediSimonovits2013,Janzer2023,JanzerSudakov2024,OpenAI2026}. A fundamental question in extremal graph theory is which exponents can occur in Tur\'an numbers. Erd\H{o}s and Simonovits~\cite{Erdos1981} conjectured that for every rational number $\beta\in(1,2)$, there exists a bipartite graph $B$ such that $\ex(n,B)=\Theta(n^\beta)$. Bukh and Conlon~\cite{BukhConlon2018} proved the finite-family version of this conjecture, showing that for every rational number $\beta\in(1,2)$, there exists a finite family of graphs $\mathcal B$ such that $\ex(n,\mathcal B)=\Theta(n^\beta)$. Following a series of advances~\cite{ConlonJanzer2022,ConlonJanzerLee2021,JiangMaYepremyan2022,JiangQiu2020,JiangQiu2023,KangKimLiu2021}, the Erd\H{o}s--Simonovits rational exponents conjecture was recently resolved, with a proof announced by Epoch AI and subsequently presented by Conlon et al.~\cite{ConlonEtAl2026}.

In the setting of generalized Tur\'an numbers, Gerbner and Palmer~\cite{GerbnerPalmer2026} proposed the \emph{generalized rational exponents conjecture}, which asserts that for every rational number $\alpha\ge 1$, there exist graphs $H$ and $F$ such that $\ex(n,H,F)=\Theta(n^\alpha)$. For finite forbidden families, the result of Bukh and Conlon~\cite{BukhConlon2018} was extended by English, Halfpap and Krueger~\cite{EnglishHalfpapKrueger2025}, who showed that for every integer $t\ge 2$ and every rational number $\alpha\in[1,t]$, there exists a finite family of graphs $\mathcal F$ such that $\ex(n,K_t,\mathcal F)=\Theta(n^\alpha)$. English and Spiro~\cite{EnglishSpiro2025} further studied the corresponding problem for arbitrary graphs $H$. For a single forbidden graph, Janzer, Longbrake and Yepremyan~\cite{JanzerLongbrakeYepremyan2026} showed that for every graph $H$ containing at least one edge, there are infinitely many rational numbers $\alpha$ for which $\ex(n,H,F)=\Theta(n^\alpha)$ for some graph $F$. Recently, Hou and Yang~\cite{HouYang2026} proved the generalized rational exponents conjecture. Moreover, in their construction, the graph $H$ is connected and has diameter at most $3$, but the forbidden graph $F$ is disconnected. This led them to pose the following question.

\begin{question}[Hou and Yang~{\cite[Question~7.1]{HouYang2026}}]\label{ques:HY}
For every rational number $\alpha\ge 1$, do there exist connected graphs $H_\alpha$ and $F_\alpha$ such that $\ex(n,H_\alpha,F_\alpha)=\Theta(n^\alpha)?$
\end{question}

The recent resolution of the classical rational exponents conjecture~\cite{ConlonEtAl2026} gives an affirmative answer to Question~\ref{ques:HY} for $\alpha\in[1,2]$. However, it does not provide a uniform bound on the diameter of the forbidden graph, nor does it directly extend to rational exponents greater than $2$. In particular, given a connected bipartite graph $B$ with $\ex(n,B)=\Theta(n^\beta)$ for some rational number $\beta\in(1,2)$, it is not clear how to construct connected graphs $H$ and $F$ such that $\ex(n,H,F)=\Theta(n^{\beta+k})$ for every positive integer $k$. A further question is whether the same forbidden graph $F$ can be used for all nonnegative integers $k$.

We answer Question~\ref{ques:HY} affirmatively.
In fact, we can prescribe an entire matrix of rational exponents.
Deleting an edge of $H$ selects a row, and deleting an edge of $F$ selects a column.

Write $[d]=\{1,\ldots,d\}$ for a positive integer $d$.
For $e\in E(G)$, let $G-e$ denote the graph obtained by deleting $e$ and retaining all vertices.
A \emph{star} with center $x$ and edges $e_i=xu_i$, $i\in[d]$, consists of the distinct vertices $x,u_1,\ldots,u_d$ and these $d$ edges.
Two graphs \emph{share} this star if both contain it as a subgraph.
A graph is \emph{connected} if every two vertices are joined by a path.
For a connected graph $G$, let $\dist_G(u,v)$ be the minimum number of edges in a path from $u$ to $v$, and let $\diam(G)=\max_{u,v\in V(G)}\dist_G(u,v)$ be its diameter.

\begin{theorem}\label{thm:main}
For every positive integer $d$ and every matrix $(\alpha_{ij})_{i,j\in[d]}$ of rational numbers in $[1,\infty)$, there exist connected graphs $H$ and $F$ on the same vertex set sharing a star with edges $e_1,\ldots,e_d$ such that
\[
\ex(n,H-e_i,F-e_j)=\Theta(n^{\alpha_{ij}})
\qquad (i,j\in[d]).
\]
Moreover, $\diam(H)=\diam(H-e_i)=2$ and $\diam(F)=\diam(F-e_j)=4$ for all $i,j\in[d]$.
\end{theorem}

The case $d=1$ settles Question~\ref{ques:HY}.
For $d=2$ and any rational $\beta>1$, taking $\alpha_{11}=\alpha_{22}=1$ and $\alpha_{12}=\alpha_{21}=\beta$ gives
\[
\ex(n,H-e_i,F-e_j)=
\begin{cases}
\Theta(n) & \text{if } i=j,\\
\Theta(n^\beta) & \text{if } i\ne j.
\end{cases}
\]

Fixing a column gives a single connected forbidden graph for any finite list of rational exponents in $[1,\infty)$.
Our construction also realizes all their nonnegative integer translates with the same forbidden graph.

\begin{corollary}\label{cor:denominator}
For every positive integer $d$, there is a connected graph $F_d$ of diameter four such that for every nonnegative integer $k$ there is a connected graph $H_{d,k}$ of diameter two satisfying
\[
\ex(n,H_{d,k},F_d)=\Theta(n^{1+k/d}).
\]
\end{corollary}

Thus $F_d$ works for every rational $\alpha\ge1$ whose denominator in lowest terms divides $d$.

In Section~\ref{sec:transfer} we replace a finite family of connected forbidden graphs by a single connected graph, preserving the extremal number up to a fixed shift in the order of the host graph.
Applying this identity twice in Section~\ref{sec:selection} allows us to select the column by deleting an edge.
In Section~\ref{sec:matrix} we construct the rows using the theorem of English, Halfpap and Krueger~\cite{EnglishHalfpapKrueger2025} on counting cliques.

\section{An exact reduction to one connected forbidden graph}\label{sec:transfer}

The \emph{order} of a graph $G$ is $v(G)$, which may be zero.
For $x\in V(G)$, write $N_G(x)=\{u\in V(G):xu\in E(G)\}$ for its neighborhood and $d_G(x)=|N_G(x)|$ for its degree.
Vertices of degree $0$, $1$ and $v(G)-1$ are called \emph{isolated vertices}, \emph{leaves} and \emph{universal vertices}, respectively.
For $U\subseteq V(G)$, let $G[U]$ be the graph on $U$ containing all edges of $G$ with both endpoints in $U$, and put $G-x=G[V(G)\setminus\{x\}]$.
We identify a clique with its vertex set, so an $s$-clique is a set of $s$ pairwise adjacent vertices.
We use $\sqcup$ for disjoint union, taking vertex-disjoint copies of the graphs involved.
Throughout, $f(n)=\Theta(g(n))$ means that $c_1g(n)\le f(n)\le c_2g(n)$ for all sufficiently large $n$, where $c_1,c_2>0$ depend only on the fixed graphs and parameters.

A \emph{rooted graph} is a graph with a distinguished vertex, called its \emph{root}.
For a graph $B$ rooted at $r$ and an arbitrary graph $P$, define the rooted graph $B\ast P$ by
\[
V(B\ast P)=V(B)\sqcup V(P),\qquad
E(B\ast P)=E(B)\sqcup E(P)\sqcup\{ru:u\in V(P)\}.
\]
Its root is $r$.
For $K_s\ast P$ we may root $K_s$ at any vertex.
If $s\ge2$ and $v(P)\ge1$, then $r$ is the unique universal vertex of $K_s\ast P$ and $\diam(K_s\ast P)=2$, since there are no edges between $K_s-r$ and $P$.

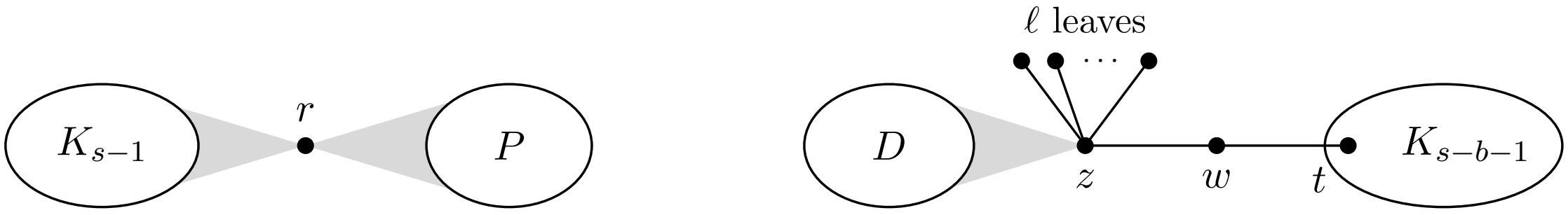
\begin{figure}[htbp]
\centering
\begin{subfigure}[b]{.42\textwidth}
\centering
\begin{tikzpicture}[x=1cm,y=1cm,line width=.65pt,
   dot/.style={circle,fill=black,inner sep=1.6pt}]
  \path[use as bounding box] (-1.05,-.85) rectangle (4.9,1.37);
  \fill[black!15] (0,.58)--(1.92,0)--(0,-.58)--cycle
     (3.84,.58)--(1.92,0)--(3.84,-.58)--cycle;
  \draw[fill=white] (0,0) ellipse (.91 and .58);
  \draw[fill=white] (3.84,0) ellipse (.78 and .58);
  \node at (0,0) {$K_{s-1}$};
  \node at (3.84,0) {$P$};
  \node[dot,label=above:{$r$}] at (1.92,0) {};
\end{tikzpicture}
\caption{The counting graph $K_s\ast P$.}
\end{subfigure}\hfill
\begin{subfigure}[b]{.55\textwidth}
\centering
\begin{tikzpicture}[x=1cm,y=1cm,line width=.65pt,
   dot/.style={circle,fill=black,inner sep=1.6pt}]
  \path[use as bounding box] (-1,-.85) rectangle (6.4,1.37);
  \fill[black!15] (0,.58)--(1.85,0)--(0,-.58)--cycle;
  \draw[fill=white] (0,0) ellipse (.8 and .58);
  \node at (0,0) {$D$};
  \draw[fill=white] (5.23,0) ellipse (1.12 and .58);
  \node at (5.44,0) {$K_{s-b-1}$};
  \draw (1.85,0)--(4.33,0);
  \node[dot,label=below:{$z$}] at (1.85,0) {};
  \node[dot,label=below:{$w$}] at (3.09,0) {};
  \node[dot,label=below left:{$t$}] at (4.33,0) {};
  \foreach \u in {1.25,1.57,2.45}
    \draw (1.85,0)--(\u,.8) node[dot]{};
  \node[font=\scriptsize] at (2.02,.8) {$\cdots$};
  \node[font=\small] at (1.85,1.19) {$\ell$ leaves};
\end{tikzpicture}
\caption{The forbidden graph $R_s^\ell(D)$.}
\end{subfigure}
\caption{Each shaded region denotes all edges from a marked vertex to the indicated graph. The marked vertex $t$ belongs to the $(s-b-1)$-clique.}
\label{fig:reduction}
\end{figure}

Let $\mathcal C(D)$ be the family of connected components of a graph $D$, with one representative of each isomorphism type.
A component is a maximal connected subgraph.
Suppose $D$ has $b\ge2$ vertices and no isolated vertices.
For integers $s\ge2b+2$ and $\ell\ge0$, form $R_s^\ell(D)$ from disjoint copies of $D$ and a clique $T$ of order $s-b-1$.
Add two vertices $z,w$, join $z$ to every vertex of $D$, and add the edges $zw$ and $wt$ for some $t\in T$.
Finally, attach $\ell$ leaves to $z$, that is, add $\ell$ new vertices adjacent only to $z$.
Figure~\ref{fig:reduction} illustrates the constructions.

We have
\[
v(K_s\ast P)=s+v(P),\qquad v(R_s^\ell(D))=b+(s-b-1)+2+\ell=s+1+\ell.
\]
Every vertex outside $T$ is at distance at most one from $z$, and every vertex of $T$ is at distance at most three from $z$.
As $T$ is a clique and every vertex of $D$ is at distance four from every vertex of $T\setminus\{t\}$, $\diam(R_s^\ell(D))=4$.

Following Hou and Yang~\cite{HouYang2026}, we use a clique one vertex too small to contain the forbidden graph $R_s^0(D)$.
The path $zwt$ forces the sets in which we count copies of $P$ to be pairwise disjoint.

\begin{lemma}\label{lem:transfer}
Let $D$ be a graph of order $b\ge2$ without isolated vertices.
For every graph $P$ with at least one vertex and all integers $n,s,\ell$ with $n\ge s\ge2b+2$ and $0\le\ell<v(P)$,
\begin{equation}\label{eq:transfer}
\ex(n,K_s\ast P,R_s^\ell(D))=\ex(n-s,P,\mathcal C(D)).
\end{equation}
\end{lemma}

\begin{proof}
For the lower bound, let $J$ be a $\mathcal C(D)$-free graph of order $n-s$ attaining the maximum on the right of~\eqref{eq:transfer}.
Write $C$ for the designated $s$-clique of $K_s\ast J$ and $r$ for its root.
Since $K_b$ contains every component of $D$, the graph $J$ is $K_b$-free.
A clique meeting $V(J)$ uses at most $b-1$ vertices of $J$ and at most one vertex of $C$, namely $r$.
Thus every clique of order $|T|=s-b-1\ge b+1$ lies in $C$.

Suppose $K_s\ast J$ contains a copy of $R_s^0(D)$ and identify its vertices with their images.
Then $T\subseteq C$, but the copy has $s+1$ vertices and hence meets $V(J)$.
By connectedness the copy contains $r$, the only vertex of $C$ adjacent to $J$.
Deleting $r$ from the copy therefore leaves a component entirely in $J$.

For any vertex $v$ of $R_s^0(D)$, every component of $R_s^0(D)-v$ disjoint from $T$ contains a whole component of $D$.
Indeed, deleting $z$ separates the components of $D$, deleting $w$ or $t$ leaves all of $D$ connected to $z$, and deleting any other vertex leaves the graph connected.
Taking $v=r$ now gives a component of $D$ in $J$, a contradiction.
Thus $K_s\ast J$ is $R_s^0(D)$-free and hence $R_s^\ell(D)$-free.
Each copy of $P$ in $J$ extends to a distinct copy of $K_s\ast P$ by adjoining $C$ and the edges from $r$ to that copy.

For the upper bound, let $G$ be an $n$-vertex $R_s^\ell(D)$-free graph.
Let $Z$ be the set of roots of copies of $K_s\ast P$ in $G$.
We may assume $Z\ne\varnothing$, since otherwise the count is zero.
For each $x\in Z$, choose an $s$-clique $C_x$ through $x$ and put
\[
U_x=N_G(x)\setminus C_x.
\]
No copy of $R_s^0(D)$ can have $z$ at $x$.
Indeed, $x$ is universal in a copy of $K_s\ast P$, so $d_G(x)\ge s+v(P)-1$.
A copy of $R_s^0(D)$ with $z$ at $x$ would leave at least $d_G(x)-s\ge v(P)-1\ge\ell$ neighbors of $x$ unused, enough to attach the leaves.

We first deduce that $G[U_x]$ is $\mathcal C(D)$-free.
Otherwise, place $z$ at $x$ and a component $A$ of $D$ on a copy in $G[U_x]$.
The only edges from $A$ to the rest of $R_s^0(D)$ go to $z$.
Thus the remaining $s-v(A)\le s-1$ vertices fit in $C_x\setminus\{x\}$, a contradiction.

Next we claim that for every $s$-clique $C$ in $G$,
\begin{equation}\label{eq:separation}
N_G(u)\cap C\subseteq\{x\}\qquad(x\in Z,\ u\in U_x).
\end{equation}
Suppose $y\in N_G(u)\cap C$ with $y\ne x$.
Place $z,w,t$ at $x,u,y$, respectively.
Since $y\in C\setminus\{x,u\}$ and $|C\setminus\{x,u\}|\ge s-2\ge |T|$, we can place all of $T$ in this set.
As $u\notin C_x$, at least $(s-1)-|T|=b$ vertices of $C_x\setminus\{x\}$ remain unused.
Placing $D$ there gives a copy of $R_s^0(D)$ with $z$ at $x$, a contradiction.

By~\eqref{eq:separation}, no vertex of $U_x$ lies in an $s$-clique, since it would have $s-1>1$ neighbors in that clique.
Hence $C_x$ is the unique $s$-clique through $x$, since any other such clique would meet $U_x$.
Also, if $u\in U_x\cap U_y$ with $x,y\in Z$, then $y\in N_G(u)\cap C_y$, so~\eqref{eq:separation} gives $y=x$.
Thus the sets $U_x$ are pairwise disjoint.

Deleting $C_x$ from a copy of $K_s\ast P$ rooted at $x$ leaves a copy of $P$ in $G[U_x]$.
Conversely, each such copy of $P$ extends uniquely by adjoining the clique $C_x$ and all edges from $x$ to the copy.
Since each copy has a unique root,
\[
N(K_s\ast P,G)=\sum_{x\in Z}N(P,G[U_x]).
\]
The disjoint union $\bigsqcup_{x\in Z}G[U_x]$ has at most $n-s$ vertices, as it avoids every $C_x$.
It remains $\mathcal C(D)$-free after adding isolated vertices to reach order $n-s$, since every member of $\mathcal C(D)$ is connected and has an edge.
All copies in the sum survive, so the sum is at most $\ex(n-s,P,\mathcal C(D))$, even if $P$ is disconnected.
\end{proof}

\section{Selecting a forbidden family by deleting one edge}\label{sec:selection}

Choosing a common value of $s$ in Lemma~\ref{lem:transfer} gives forbidden graphs of equal order.
A clique of that order contains a copy of each of them.
This lets us select a forbidden family by deleting one edge.

\begin{proposition}\label{prop:selection}
Let $d\ge1$ be an integer and let $\mathcal F_1,\ldots,\mathcal F_d$ be nonempty finite families of connected graphs, each graph having at least one edge.
Suppose that $P$ contains a star with edges $e_i=xu_i$ for $i\in[d]$.
Then for some integer $c\ge1$ there are connected graphs $H$ and $F$ on a common vertex set of size $c+v(P)$ with the following properties.
They share the given star, and $H$ has a universal vertex outside the star.
Let $H^{(k)}$ be obtained by attaching $k$ leaves to this vertex, with $H^{(0)}=H$.
For all $i,j\in[d]$ and integers $k\ge0$ and $n\ge v(H)+k$,
\begin{equation}\label{eq:selection}
\ex(n,H^{(k)}-e_i,F-e_j)
=\binom{n-v(H)}{k}\ex(n-c,P-e_i,\mathcal F_j).
\end{equation}
Moreover, $\diam(H)=\diam(H^{(k)}-e_i)=2$ and $\diam(F)=\diam(F-e_j)=4$.
\end{proposition}

\begin{proof}
For each $j\in[d]$, form $D_j=\bigsqcup_{A\in\mathcal F_j}A$.
Set
\[
q=2\max_{j\in[d]}v(D_j)+2,\qquad
X=K_q\ast P,\qquad Q_j=R_q^0(D_j)\quad(j\in[d]).
\]
Then $\mathcal C(D_j)=\mathcal F_j$ up to isomorphism, and $v(Q_j)=q+1$ for every $j$.
Since $X-e_i=K_q\ast(P-e_i)$, Lemma~\ref{lem:transfer} gives
\begin{equation}\label{eq:first}
\ex(n,X-e_i,Q_j)=\ex(n-q,P-e_i,\mathcal F_j)
\qquad(n\ge q).
\end{equation}

Take pairwise disjoint copies of $K_{q+1},Q_1,\ldots,Q_d$.
Label one vertex of $K_{q+1}$ by $x$ and one vertex of each $Q_j$ by $u_j$.
Add the edges $e_j=xu_j$ to obtain a connected graph $D$.
One component of $D-e_j$ is $Q_j$.
The other contains $K_{q+1}$, hence also a copy of $Q_j$ since $v(Q_j)=q+1$ and copies need not be induced.
Thus for every graph $G$,
\begin{equation}\label{eq:component}
G\text{ is }\mathcal C(D-e_j)\text{-free}
\quad\Longleftrightarrow\quad
G\text{ is }Q_j\text{-free}.
\end{equation}

Now put
\[
s=2v(D)+2,\qquad c=s+q,\qquad
H=K_s\ast X,\qquad F=R_s^{v(X)-1}(D).
\]
The $v(X)-1$ leaves in $F$ ensure that $v(F)=s+v(X)=v(H)=c+v(P)$.
We can therefore identify the two vertex sets while fixing $x,u_1,\ldots,u_d$.

Attach the $k$ leaves to the root of $K_s$ in $H$, which is universal and lies outside $P$.
Writing $kK_1$ for $k$ isolated vertices, with $0K_1$ the empty graph, we have
\[
H^{(k)}-e_i=K_s\ast\bigl((X-e_i)\sqcup kK_1\bigr),
\qquad F-e_j=R_s^{v(X)-1}(D-e_j).
\]
These descriptions give the asserted diameters.
Lemma~\ref{lem:transfer} applies again, since $D-e_j$ has the same order as $D$ and no isolated vertices, and
\[
v(X)-1<v\bigl((X-e_i)\sqcup kK_1\bigr)=v(X)+k.
\]
Attaching leaves, as in Hou and Yang~\cite{HouYang2026}, now gives an exact factor.
Fix $n\ge v(H)+k$.
For every graph $G$ of order $n-s$,
\[
N((X-e_i)\sqcup kK_1,G)=\binom{n-v(H)}{k}N(X-e_i,G).
\]
Indeed, we may add any $k$ of the $n-s-v(X)=n-v(H)$ vertices outside a copy of $X-e_i$, omitting all edges incident with the new vertices.
Conversely, $X-e_i=K_q\ast(P-e_i)$ has no isolated vertices, so removing the isolated vertices recovers the original copy uniquely.

The binomial factor is independent of $G$.
Maximizing over $Q_j$-free graphs and using Lemma~\ref{lem:transfer}, \eqref{eq:component} and~\eqref{eq:first}, we obtain
\begin{align*}
\ex(n,H^{(k)}-e_i,F-e_j)
&=\ex(n-s,(X-e_i)\sqcup kK_1,Q_j)\\
&=\binom{n-v(H)}{k}\ex(n-s,X-e_i,Q_j)\\
&=\binom{n-v(H)}{k}\ex(n-c,P-e_i,\mathcal F_j).
\end{align*}
This proves~\eqref{eq:selection}.
\end{proof}

\section{Proofs of the main results}\label{sec:matrix}

It remains to construct $P$ and the families $\mathcal F_j$ in Proposition~\ref{prop:selection}.
We will recover the row index $i$ from the degree of $u_i$ after deleting $xu_i$.

\begin{proof}[Proof of Theorem~\ref{thm:main}]
Choose an integer $t\ge3$ with $t>\max_{i,j\in[d]}\alpha_{ij}$.
By the theorem of English, Halfpap and Krueger~\cite{EnglishHalfpapKrueger2025}, there are finite families $\mathcal A_{ij}$ such that
\begin{equation}\label{eq:input}
\ex(n,K_t,\mathcal A_{ij})=\Theta(n^{\alpha_{ij}})
\qquad(i,j\in[d]).
\end{equation}
Each family is nonempty, since otherwise the maximum would be $\binom{n}{t}=\Theta(n^t)$.
The members of $\mathcal A_{ij}$ need not be connected.

\medskip
\noindent\emph{Distinguishing the rows.}
Let $a$ be the largest order of a graph in any $\mathcal A_{ij}$.
For $0\le h\le d$, take a clique $C_h$ of order $a+h+1$.
With $x$ the vertex of $K_1$, put
\[
M=K_1\ast\left(\bigsqcup_{h=0}^d C_h\right),\qquad m=v(M).
\]
For each $i\in[d]$, choose $u_i\in C_i$, set $e_i=xu_i$ and root $M_i=M-e_i$ at $x$.
Taking $P=M\ast K_t$ gives
\[
P-e_i=M_i\ast K_t\qquad(i\in[d]).
\]
Figure~\ref{fig:stars} shows the common star in $M$ and in the graph $D$ of Proposition~\ref{prop:selection}.

\begin{figure}[htbp]
\centering
\begin{subfigure}[b]{.47\textwidth}
\centering
\begin{tikzpicture}[x=1cm,y=1cm,line width=.6pt,
    dot/.style={circle,fill=black,inner sep=1.5pt}]
  \path[use as bounding box] (-3,-1.86) rectangle (3,1.86);
  \foreach \i/\a/\b in {1/-1/1,2/1/1,3/-1/-1,0/1/-1}{
    \begin{scope}[xscale=\a,yscale=\b]
      \fill[black!15] (0,0)--(1.40,1.59)--(2.38,.56)--cycle;
      \draw[fill=white] (1.95,1.08) ellipse (.98 and .59);
      \ifnum\i>0
        \node at (2.30,1.08) {$C_{\i}$};
        \draw[line width=.95pt] (0,0)--(1.20,1.02) node[dot]{};
        \node[font=\small] at (1.58,1.05) {$u_{\i}$};
        \node[font=\small] at (.43,.87) {$e_{\i}$};
      \else
        \node at (1.95,1.08) {$C_{\i}$};
      \fi
    \end{scope}
  }
  \node[dot,label=right:{$x$}] at (0,0) {};
\end{tikzpicture}
\caption{Deleting $e_i$ in $M$ selects row $i$.}
\end{subfigure}\hfill
\begin{subfigure}[b]{.51\textwidth}
\centering
\begin{tikzpicture}[x=1cm,y=1cm,line width=.6pt,
    dot/.style={circle,fill=black,inner sep=1.5pt}]
  \path[use as bounding box] (-1.35,-1.86) rectangle (5.35,1.86);
  \draw[fill=white] (0,0) ellipse (1.19 and .98);
  \node at (-.14,0) {$K_{q+1}$};
  \foreach \i/\b in {1/1.29,2/0,3/-1.29}{
    \draw[fill=white] (4.06,\b) ellipse (1.15 and .48);
    \node at (4.56,\b) {$Q_{\i}$};
    \draw[line width=.95pt] (.94,0)--(3.15,\b) node[dot]{};
    \node[font=\small] at (3.59,\b) {$u_{\i}$};
  }
  \node[dot,label=above left:{$x$}] at (.94,0) {};
  \node[font=\small] at (2,1.02) {$e_1$};
  \node[font=\small] at (2.47,.25) {$e_2$};
  \node[font=\small] at (2,-1.02) {$e_3$};
\end{tikzpicture}
\caption{Deleting $e_j$ in $D$ selects column $j$.}
\end{subfigure}
\caption{The common star for $d=3$. In $M$, the shading denotes all edges from $x$ to each clique $C_h$. In $D$, the edge $xu_j$ is the only edge joining $Q_j$ to the rest of the graph.}
\label{fig:stars}
\end{figure}
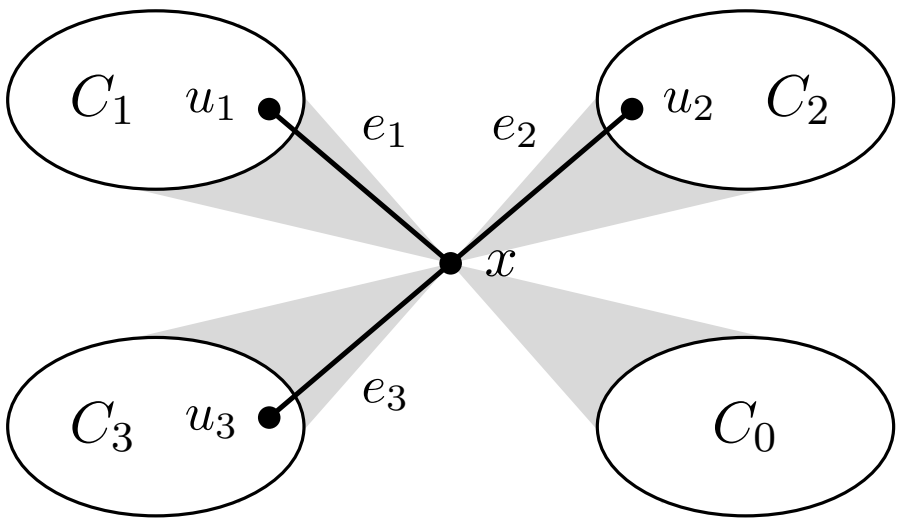
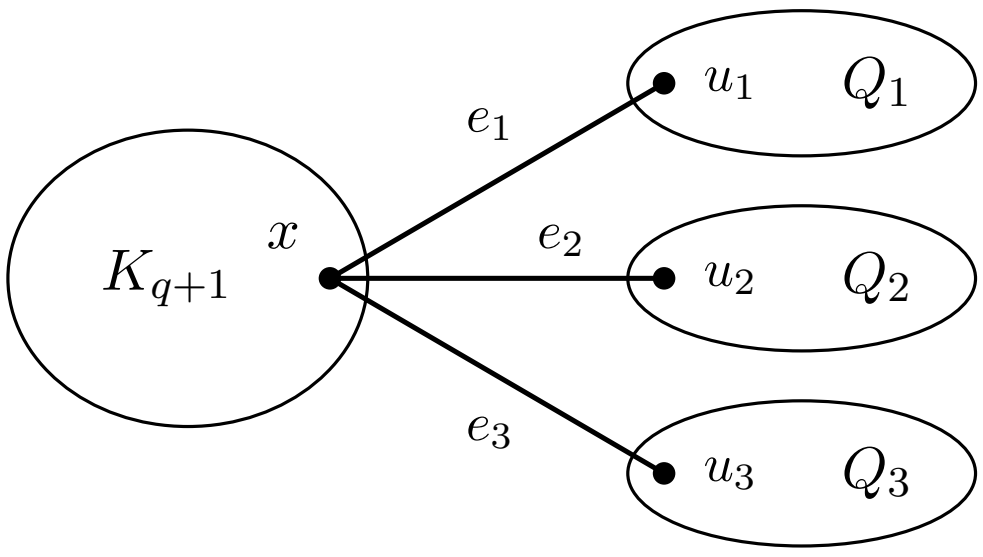

Each $M_i$ is connected, since $u_i$ still has a neighbor in $C_i$ adjacent to $x$.
As $m\ge1+|C_0|+|C_d|$, we have
\[
d_{M_i}(x)=m-2>a+d+1\ge d_{M_i}(v)\qquad(v\ne x).
\]
Thus $x$ is the unique vertex of maximum degree.
We can recover $i$ from $M_i$ because
\[
V(M_i)\setminus\bigl(\{x\}\cup N_{M_i}(x)\bigr)=\{u_i\},
\qquad d_{M_i}(u_i)=a+i.
\]
In particular, the graphs $M_i$ are pairwise nonisomorphic.
Every vertex of $M_i$ lies in an $(a+1)$-clique, since the $C_h$ are intact and $x$ is adjacent to all of $C_0$.

\medskip
\noindent\emph{The forbidden families.}
For $j\in[d]$, let $\mathcal F_j$ consist of the following graphs, taken up to isomorphism.
\begin{enumerate}
\renewcommand{\labelenumi}{(\roman{enumi})}
\setlength{\itemsep}{2pt}
\item $M_i\ast A$ for $i\in[d]$ and $A\in\mathcal A_{ij}$.
\item All connected graphs $B$ with $v(B)\le2m+1$ and $\sum_{h=1}^d N(M_h,B)\ge2$.
\end{enumerate}
The order bound in~(ii) ensures finiteness.
All members are connected and have an edge, since in~(i) the vertex $x$ is adjacent to all of $A$ even when $A$ is disconnected.

\medskip
\noindent\emph{Counting copies.}
Fix $i,j\in[d]$ and let $G$ be $\mathcal F_j$-free.
For each copy $S$ of $M_i$ in $G$, let $x_S$ be the unique vertex of maximum degree in $S$ and set
\[
U_S=N_G(x_S)\setminus V(S).
\]
The degree determining $x_S$ is taken in $S$, so additional edges of $G$ on $V(S)$ do not affect this choice.
By~(i), $G[U_S]$ is $\mathcal A_{ij}$-free, since any copy of $A\in\mathcal A_{ij}$ there would extend $S$ to a copy of $M_i\ast A$.

By~(ii), the sets $V(S)\cup U_S$ are pairwise disjoint.
Indeed, if $u$ belongs to two such sets for $S\ne S'$, then $G[V(S)\cup V(S')\cup\{u\}]$ is connected, has at most $2m+1$ vertices and contains both copies.
This also applies when $S$ and $S'$ have the same vertex set but different edge sets.

Every copy of $P-e_i=M_i\ast K_t$ consists of a copy $S$ of $M_i$, a $t$-clique in $U_S$ and the edges from $x_S$ to that clique.
Conversely, each such pair determines a unique copy.
Pairs with different $S$ give vertex-disjoint copies, and for fixed $S$ distinct cliques give distinct vertex sets.
Summing over all copies $S$ of $M_i$ in $G$, we obtain
\begin{equation}\label{eq:copies}
N(P-e_i,G)=\sum_S N(K_t,G[U_S]).
\end{equation}

\medskip
\noindent\emph{Extremal bounds.}
For every $n\ge1$ we claim that
\begin{equation}\label{eq:bounds}
\ex(n,K_t,\mathcal A_{ij})
\le\ex(n+m,P-e_i,\mathcal F_j)
\le n\max_{1\le h\le n}\frac{\ex(h,K_t,\mathcal A_{ij})}{h}.
\end{equation}
For the upper bound, take $v(G)=n+m$ in~\eqref{eq:copies}.
Since the sets $V(S)\cup U_S$ are disjoint and $v(S)=m$, we have $\sum_S|U_S|\le n$, including when the sum is empty.
For $U_S\ne\varnothing$, the graph $G[U_S]$ is $\mathcal A_{ij}$-free, so
\[
\frac{N(K_t,G[U_S])}{|U_S|}
\le \frac{\ex(|U_S|,K_t,\mathcal A_{ij})}{|U_S|}
\le \max_{1\le h\le n}\frac{\ex(h,K_t,\mathcal A_{ij})}{h}.
\]
Multiplying by $|U_S|$ and summing in~\eqref{eq:copies} proves the upper bound.

For the lower bound, let $J$ be an $\mathcal A_{ij}$-free graph of order $n$ attaining $\ex(n,K_t,\mathcal A_{ij})$ and put $G=M_i\ast J$.
Since $K_a$ contains every member of $\mathcal A_{ij}$, the graph $J$ is $K_a$-free.
A clique meeting $V(J)$ uses at most one vertex outside $J$, namely $x$, and hence has at most $a$ vertices.
As every vertex of each $M_h$ lies in an $(a+1)$-clique, any copy of $M_h$ in $G$ lies entirely in the designated $M_i$.
All the $M_h$ have $m$ vertices and $e(M)-1$ edges, so this copy equals $M_i$ and $h=i$.

Thus $G$ contains exactly one copy among the $M_h$, ruling out~(ii).
A copy of $M_h\ast A$ from~(i) would force $h=i$ and place all of $A$ in $J$, contrary to the choice of $J$.
Hence $G$ is $\mathcal F_j$-free.
Its sole copy $S$ of $M_i$ satisfies $U_S=V(J)$, so~\eqref{eq:copies} gives $N(P-e_i,G)=N(K_t,J)$.
This proves~\eqref{eq:bounds}.

By~\eqref{eq:input}, $\ex(h,K_t,\mathcal A_{ij})\le Ch^{\alpha_{ij}}$ for some constant $C$ and all $h\ge1$.
Since $\alpha_{ij}\ge1$, the right-hand side of~\eqref{eq:bounds} is at most $Cn^{\alpha_{ij}}$, while the left-hand side is $\Theta(n^{\alpha_{ij}})$.
Thus Proposition~\ref{prop:selection} with $k=0$ gives the common star, the required diameters and
\[
\ex(n,H-e_i,F-e_j)=\ex(n-c,P-e_i,\mathcal F_j)=\Theta(n^{\alpha_{ij}}),
\]
since $m$ and $c$ are fixed.
\end{proof}

\begin{proof}[Proof of Corollary~\ref{cor:denominator}]
Use the construction above with $\alpha_{ij}=1+(i-1)/d$ for all $i,j\in[d]$, and fix $F_d=F-e_1$.
Given $k\ge0$, write $k=\ell d+i-1$ with $\ell\ge0$ and $i\in[d]$.
Take $H_{d,k}=H^{(\ell)}-e_i$.
For $n\ge v(H)+\ell$, applying~\eqref{eq:selection} with $\ell$ leaves and with no leaves gives
\[
\ex(n,H_{d,k},F_d)
=\binom{n-v(H)}{\ell}\ex(n,H-e_i,F-e_1)
=\Theta(n^{1+k/d}),
\]
since $\ell$ is fixed and $\ell+\alpha_{i1}=1+k/d$.
The diameters follow from Proposition~\ref{prop:selection}.
\end{proof}

\section*{Declaration of generative AI use}
AI tools were used to assist in discussing proof strategies, checking proofs, and polishing the exposition of this paper. The authors have carefully reviewed all outputs from these tools and take full responsibility for the mathematical content of the manuscript.


\begin{thebibliography}{99}

\bibitem{AlonRonyaiSzabo1999}
N.~Alon, L.~R\'onyai, and T.~Szab\'o.
\newblock Norm-graphs: variations and applications.
\newblock \emph{J. Combin. Theory Ser. B}, 76(2):280--290, 1999.

\bibitem{AlonShikhelman2016}
N.~Alon and C.~Shikhelman.
\newblock Many $T$ copies in $H$-free graphs.
\newblock \emph{J. Combin. Theory Ser. B}, 121:146--172, 2016.

\bibitem{BondySimonovits1974}
J.~A. Bondy and M.~Simonovits.
\newblock Cycles of even length in graphs.
\newblock \emph{J. Combin. Theory Ser. B}, 16:97--105, 1974.

\bibitem{Bukh2015}
B.~Bukh.
\newblock Random algebraic construction of extremal graphs.
\newblock \emph{Bull. Lond. Math. Soc.}, 47(6):939--945, 2015.

\bibitem{Bukh2024}
B.~Bukh.
\newblock Extremal graphs without exponentially small bicliques.
\newblock \emph{Duke Math. J.}, 173(11):2039--2062, 2024.

\bibitem{BukhConlon2018}
B.~Bukh and D.~Conlon.
\newblock Rational exponents in extremal graph theory.
\newblock \emph{J. Eur. Math. Soc.}, 20(7):1747--1757, 2018.

\bibitem{ConlonJanzer2022}
D.~Conlon and O.~Janzer.
\newblock Rational exponents near two.
\newblock \emph{Adv. Comb.}, Paper No.~9, 10~pp., 2022.

\bibitem{ConlonEtAl2026}
D.~Conlon, O.~Janzer, T.~Jiang, J.~Kim, J.~Lee, H.~Liu, S.~Longbrake, and L.~Yepremyan.
\newblock A proof of the rational exponents conjecture.
\newblock \href{https://arxiv.org/abs/2610.18713}{arXiv:2610.18713}, 2026.

\bibitem{ConlonJanzerLee2021}
D.~Conlon, O.~Janzer, and J.~Lee.
\newblock More on the extremal number of subdivisions.
\newblock \emph{Combinatorica}, 41(4):465--494, 2021.

\bibitem{EnglishHalfpapKrueger2025}
S.~English, A.~Halfpap, and R.~A. Krueger.
\newblock \href{https://doi.org/10.1137/24M1695671}{Rational exponents for cliques}.
\newblock \emph{SIAM J. Discrete Math.}, 39(2):1246--1268, 2025.

\bibitem{EnglishSpiro2025}
S.~English and S.~Spiro.
\newblock Rational exponents for general graphs.
\newblock \href{https://arxiv.org/abs/2506.19061}{arXiv:2506.19061}, 2025.

\bibitem{ErdosStone1946}
P.~Erd\H{o}s and A.~H.~Stone.
\newblock On the structure of linear graphs.
\newblock \emph{Bull. Amer. Math. Soc.}, 52:1087--1091, 1946.

\bibitem{ErdosSimonovits1966}
P.~Erd\H{o}s and M.~Simonovits.
\newblock A limit theorem in graph theory.
\newblock \emph{Studia Sci. Math. Hungar.}, 1:51--57, 1966.

\bibitem{Erdos1981}
P.~Erd\H{o}s.
\newblock On the combinatorial problems which I would most like to see solved.
\newblock \emph{Combinatorica}, 1(1):25--42, 1981.

\bibitem{FurediSimonovits2013}
Z.~F\"uredi and M.~Simonovits.
\newblock The history of degenerate (bipartite) extremal graph problems.
\newblock In \emph{Erd\H{o}s centennial}, volume~25 of \emph{Bolyai Soc. Math. Stud.}, pages 169--264. J\'anos Bolyai Math. Soc., Budapest, 2013.

\bibitem{GerbnerPalmer2026}
D.~Gerbner and C.~Palmer.
\newblock \href{https://doi.org/10.37236/14563}{Survey of generalized Tur\'an problems---counting subgraphs}.
\newblock \emph{Electron. J. Combin., Dynamic Surveys}, DS27, 2026.

\bibitem{HouYang2026}
J.~Hou and C.~Yang.
\newblock On the generalized rational exponents conjecture.
\newblock \href{https://arxiv.org/abs/2608.19923}{arXiv:2608.19923}, 2026.

\bibitem{Janzer2023}
O.~Janzer.
\newblock Disproof of a conjecture of Erd\H{o}s and Simonovits on the Tur\'an number of graphs with minimum degree $3$.
\newblock \emph{Int. Math. Res. Not. IMRN}, (10):8478--8494, 2023.

\bibitem{JanzerLongbrakeYepremyan2026}
O.~Janzer, S.~Longbrake, and L.~Yepremyan.
\newblock On the generalized Tur\'an number of complete bipartite graphs.
\newblock \href{https://arxiv.org/abs/2606.09801}{arXiv:2606.09801}, 2026.

\bibitem{JanzerSudakov2024}
O.~Janzer and B.~Sudakov.
\newblock On the Tur\'an number of the hypercube.
\newblock \emph{Forum Math. Sigma}, 12:Paper No.~e38, 19~pp., 2024.

\bibitem{JiangMaYepremyan2022}
T.~Jiang, J.~Ma, and L.~Yepremyan.
\newblock On Tur\'an exponents of bipartite graphs.
\newblock \emph{Combin. Probab. Comput.}, 31(2):333--344, 2022.

\bibitem{JiangQiu2020}
T.~Jiang and Y.~Qiu.
\newblock Tur\'an numbers of bipartite subdivisions.
\newblock \emph{SIAM J. Discrete Math.}, 34(1):556--570, 2020.

\bibitem{JiangQiu2023}
T.~Jiang and Y.~Qiu.
\newblock Many Tur\'an exponents via subdivisions.
\newblock \emph{Combin. Probab. Comput.}, 32(1):134--150, 2023.

\bibitem{KangKimLiu2021}
D.~Y. Kang, J.~Kim, and H.~Liu.
\newblock On the rational Tur\'an exponents conjecture.
\newblock \emph{J. Combin. Theory Ser. B}, 148:149--172, 2021.

\bibitem{KovariSosTuran1954}
T.~K\H{o}v\'ari, V.~T. S\'os, and P.~Tur\'an.
\newblock On a problem of K.~Zarankiewicz.
\newblock \emph{Colloq. Math.}, 3:50--57, 1954.

\bibitem{Mantel1907}
W.~Mantel.
\newblock Vraagstuk XXVIII.
\newblock \emph{Wiskundige Opgaven}, 10(2):60--61, 1907.

\bibitem{OpenAI2026}
OpenAI.
\newblock Ten advances in mathematics and theoretical computer science.
\newblock \href{https://openai.com/index/ten-advances-in-mathematics/}{Technical report}, 2026.

\bibitem{Turan1941}
P.~Tur\'an.
\newblock On an extremal problem in graph theory.
\newblock \emph{Mat. Fiz. Lapok}, 48:436--452, 1941.

\end{thebibliography}
\end{document}